\documentclass[11pt,letterpaper]{article}
\usepackage[margin=1in]{geometry}
\usepackage[T1]{fontenc}
\usepackage{lmodern}
\usepackage{amsmath,amssymb,amsthm,mathtools}
\usepackage{microtype}
\usepackage{xcolor,tikz}
\usetikzlibrary{positioning}
\usepackage[hidelinks]{hyperref}
\hypersetup{pdftitle={Optimal bounds for the complex Paulsen problem},
  pdfauthor={Dustin G. Mixon, Tom Needham, Clayton Shonkwiler}}
\newcommand{\C}{\mathbb C}
\newcommand{\R}{\mathbb R}

\DeclareMathOperator{\tr}{tr}
\DeclareMathOperator{\Rea}{Re}
\DeclareMathOperator{\Ima}{Im}
\newtheorem{theorem}{Theorem}
\newtheorem{lemma}[theorem]{Lemma}
\newtheorem{proposition}[theorem]{Proposition}

\theoremstyle{remark}

\title{Optimal bounds for the complex Paulsen problem}
\author{Dustin G.\ Mixon\thanks{Department of Mathematics and Translational Data Analytics Institute, The Ohio State University, Columbus, OH.}
\and Tom Needham\thanks{Department of Mathematics, Florida State University, Tallahassee, FL.}
\and Clayton Shonkwiler\thanks{Department of Mathematics, Colorado State University, Fort Collins, CO.}}
\date{}

\begin{document}
\maketitle

\begin{abstract}
The Paulsen problem asks how far a nearly equal-norm, nearly Parseval frame can be from an equal-norm Parseval frame.
For complex $d\times n$ frames with $n>d$, we prove an upper bound of $3\varepsilon d$ for the squared Frobenius distance. 
When $d$ and $n$ are not relatively prime, we obtain a matching lower bound up to a universal constant for all sufficiently small $\varepsilon$.

\end{abstract}

\section{Introduction}\label{sec:introduction}

A matrix $F=[f_1\ \cdots\ f_n]\in\C^{d\times n}$ is a \emph{Parseval frame} if $FF^*=I_d$.
An \emph{equal-norm Parseval frame} also satisfies $\|f_j\|^2=d/n$ for every $j$.
In 2004, Holmes and Paulsen~\cite{HolmesPaulsen2004} numerically constructed nearly equal-norm Parseval frames for erasure robustness, leading one to wonder whether an approximate construction implied the existence of an exact one nearby.
After all, while the two conditions are easy to impose separately (one can normalize the frame operator to obtain a Parseval frame, or rescale the columns to obtain equal norms), either operation can destroy the other property.
Paulsen asked colleagues how close a nearly equal-norm Parseval frame must be to an equal-norm Parseval frame, and his question became known as the \emph{Paulsen problem}.

Quantitatively, for $0\leq\varepsilon<1$, let $\mathcal{N}_{d,n}(\varepsilon)$ denote the set of \emph{$\varepsilon$-nearly equal-norm Parseval frames}, that is, all $F\in\mathbb{C}^{d\times n}$ for which
\begin{equation}\label{eq:near-frame}
\begin{alignedat}{3}
(1-\varepsilon)I_d &{}\preceq{}& FF^* &{}\preceq{}& (1+\varepsilon)I_d,&\\
(1-\varepsilon)\frac dn &{}\leq{}& \|f_j\|^2 &{}\leq{}& (1+\varepsilon)\frac dn&\qquad\text{for every }j.
\end{alignedat}
\end{equation}
Here $A\preceq B$ means that $B-A$ is positive semidefinite.
Next, write $\mathcal E_{d,n}$ for the set of equal-norm Parseval frames in $\C^{d\times n}$, and define
\[
p_{d,n}(\varepsilon)
:=\max_{F\in\mathcal{N}_{d,n}(\varepsilon)}
\ \min_{Z\in\mathcal E_{d,n}}\|Z-F\|_F^2,
\]
where $\|\cdot\|_F$ denotes the Frobenius norm.
We seek to bound $p_{d,n}(\varepsilon)$ in terms of $d$, $n$, and $\varepsilon$. 

The first work on this problem came from Bodmann and Casazza~\cite{BC}, who used dynamical methods to flow along the manifold of Parseval frames toward a nearby point in $\mathcal{E}_{d,n}$ in the special case where $d$ and $n$ are relatively prime.
In this case, they showed that $p_{d,n}(\varepsilon)$ depends quadratically on $\varepsilon$.
The following collects consequences of~\cite[Proposition~3.1, Remark~3.2, and Theorem~3.23]{BC}.

\begin{proposition}\label{prop:known}
For integers $1\leq d\leq n$ and $0\leq\varepsilon<1$,
\[
p_{d,n}(\varepsilon)\geq
 d\bigl(1-\sqrt{1-\varepsilon}\bigr)^2
\sim\frac d4\varepsilon^2
\qquad\text{as }\varepsilon\downarrow0,
\]
with equality in the first inequality when $d=n$.
Furthermore, if $\gcd(d,n)=1$, then
\[
p_{d,n}(\varepsilon)=O_{d,n}(\varepsilon^2)
\qquad\text{as }\varepsilon\downarrow0.
\]
\end{proposition}

There is a geometric reason for the arithmetic hypothesis $\gcd(d,n)=1$.
For $n>d$, this hypothesis ensures that $\mathcal E_{d,n}$ is a smooth manifold, as shown by Dykema and Strawn~\cite{DS}; see also Strawn~\cite{Strawn} for the local geometry of more general frame varieties.
When $d$ and $n$ have a common divisor, $\mathcal E_{d,n}$ instead has singularities at \emph{orthodecomposable frames}: frames whose columns split into two nonempty groups spanning orthogonal subspaces~\cite[Corollary~2.22]{NS}.
If one group has $n'$ vectors and spans a $d'$-dimensional subspace, the Parseval and equal-norm conditions force
\[
\frac{d'}{n'}=\frac dn.
\]
This is impossible when $d$ and $n$ are relatively prime.
Conversely, when $g=\gcd(d,n)>1$, a block-diagonal sum of $g$ frames in $\mathcal E_{d/g,n/g}$ gives an orthodecomposable frame in $\mathcal E_{d,n}$.

At a regular point of the constraints, the linearization permits corrections proportional to the constraint error, consistent with squared distance of order $\varepsilon^2$.
In coordinates adapted to an orthodecomposition, the off-diagonal blocks vanish, and perturbing their entries by order $t$ changes their squared norms only by order $t^2$.
This suggests that errors of size $\varepsilon$ can require movement of size $\sqrt\varepsilon$, giving squared distance of order $\varepsilon$.

Casazza, Fickus, and Mixon~\cite{CFM} analyzed gradient descent of the frame potential to obtain the first quantitative bounds without the coprimality assumption.
Cahill and Casazza~\cite{CC} then asked whether the best $n$-independent bound on $p_{d,n}(\varepsilon)$ is $O(\varepsilon d)$.
For real frames, Kwok, Lau, Lee, and Ramachandran~\cite{KLLR} proved an $n$-independent bound of $O(\varepsilon d^{13/2})$ using continuous operator scaling and smoothed analysis.
Hamilton and Moitra~\cite{HM} subsequently gave a shorter proof, based on radial isotropic position, of the bound $O(\varepsilon d^2)$.
Ramachandran~\cite[Theorem~4.5.3 and Remark~5.2.4]{Ram} obtained $O(\varepsilon d)$ in both the real and complex settings for $n\geq Cd$ and either $n\leq e^{d/C}$ or $\varepsilon\leq1/(Cd)$, for an absolute constant $C$.
Ramachandran and Lau~\cite[Section~7]{Ramachandran2026} have announced the bound $O(\varepsilon d)$ for real frames without these restrictions, with a proof to appear in forthcoming work.

Our main result establishes $O(\varepsilon d)$ in the complex case, along with a matching lower bound (up to a constant) when $d$ and $n$ are not relatively prime and $\varepsilon$ is sufficiently small.

\begin{theorem}\label{thm:main}
For every $n>d$ and $0\leq\varepsilon<1$, it holds that
\[
p_{d,n}(\varepsilon)
\leq 3\varepsilon d.
\]
Furthermore, if $\gcd(d,n)>1$ and $\varepsilon\leq n/d-1$, then
\[
p_{d,n}(\varepsilon)
\geq\frac16\varepsilon d.
\]
\end{theorem}

Our proof uses continuous column-phase rotations and multiplication by $i$ to construct short great-circle arcs in the manifold of Parseval frames that correct the column norms.
Since these operations are specific to complex scalars, our argument does not give the corresponding upper bound for real frames.

Section~\ref{sec:orbits} supplies the orbit representatives used to construct short arcs of Parseval frames in Section~\ref{sec:parseval}.
Section~\ref{sec:general} proves the upper bound in Theorem~\ref{thm:main} using Naimark complements and normalization, and Section~\ref{sec:lower} proves the matching lower bound in the noncoprime case.

\section{Parseval frames with prescribed norms}\label{sec:orbits}

Schur--Horn~\cite{Horn} says that a Parseval frame in $\C^{d\times n}$ with prescribed squared column norms exists exactly when those values lie in $[0,1]$ and sum to $d$. Once existence is settled, we can study how the frames with those norms are organized.

Two operations preserve both Parsevalness and column norms: changing orthonormal coordinates in $\C^d$, and multiplying each column by a phase. Together they give the action
\[
U(d)\times\mathbb T^n \curvearrowright \mathbb{C}^{d\times n},
\qquad 
(U,D)\cdot Y=UYD^*,
\]
where $\mathbb T^n$ is the group of diagonal unitary matrices. 
To study frames up to these symmetries, we would like a linear subspace containing a representative of every orbit. 

The spectral theorem gives a familiar model for this kind of simplification:
In the space of real symmetric matrices, every orthogonal-conjugacy orbit meets the diagonal subspace. To recognize this subspace geometrically, fix a diagonal matrix $A$ with distinct entries. The tangent space to its orbit is
\[
\{KA-AK:K^\mathsf{T}=-K\},
\]
which consists of all symmetric matrices with zero diagonal. Thus the diagonal subspace is the normal space at $A$. This suggests looking for orbit representatives in normal spaces.

\begin{figure}[!t]
\centering
\begin{tikzpicture}[scale=0.98, line cap=round, font=\small]
  \definecolor{orbitblue}{RGB}{31,119,180}
  \definecolor{orbitgreen}{RGB}{44,160,44}
  \definecolor{normalorange}{RGB}{255,127,14}
  \definecolor{normalpurple}{RGB}{148,103,189}
  \definecolor{tangentblue}{RGB}{23,190,207}
  \draw[orbitblue, line width=0.7pt] (0,0) circle (1);
  \draw[orbitgreen, line width=0.7pt] (0,0) circle (2.2);
  \node[orbitblue] at (-0.87,1.1) {$G\cdot a$};
  \node[orbitgreen] at (-1.1,-2.3) {$G\cdot b_0$};
  \fill[orbitgreen] (120:2.2) circle (1.8pt) node[above left] {$b_0$};
  \begin{scope}[rotate=20]
    \draw[normalpurple, line width=0.9pt] (-2.75,0)--(2.95,0)
      node[right,normalpurple] {$N_a$};
    \draw[tangentblue, dashed, line width=0.7pt] (1,-2.2)--(1,2.2)
      node[above,tangentblue] {$T_a(G\cdot a)$};
    \draw[gray!85] (1,0.16)--(1.16,0.16)--(1.16,0);
   	\draw[normalorange, line width=1.5pt, ->, >=stealth, shorten >=1pt] (1,0)--(2.2,0)
         node[midway,above=-1pt,rotate=20,normalorange] {$b-a$};
    \fill[orbitblue] (1,0) circle (1.8pt) node[below left=1pt and -2pt] {$a$};
    \fill[orbitgreen] (2.2,0) circle (1.8pt) node[below right=-2pt and 1pt] {$b$};
  \end{scope}
\end{tikzpicture}
\caption{Lemma~\ref{lem:normal} for the standard action of $SO(2)$ on $\R^2$.
The orbits are concentric circles, and the closest point $b\in G\cdot b_0$ to $a$ lies on the normal line $N_a$.
Both $a$ and $b-a$ are perpendicular to the tangent to $G\cdot a$ at $a$.}
\label{fig:normal}
\end{figure}
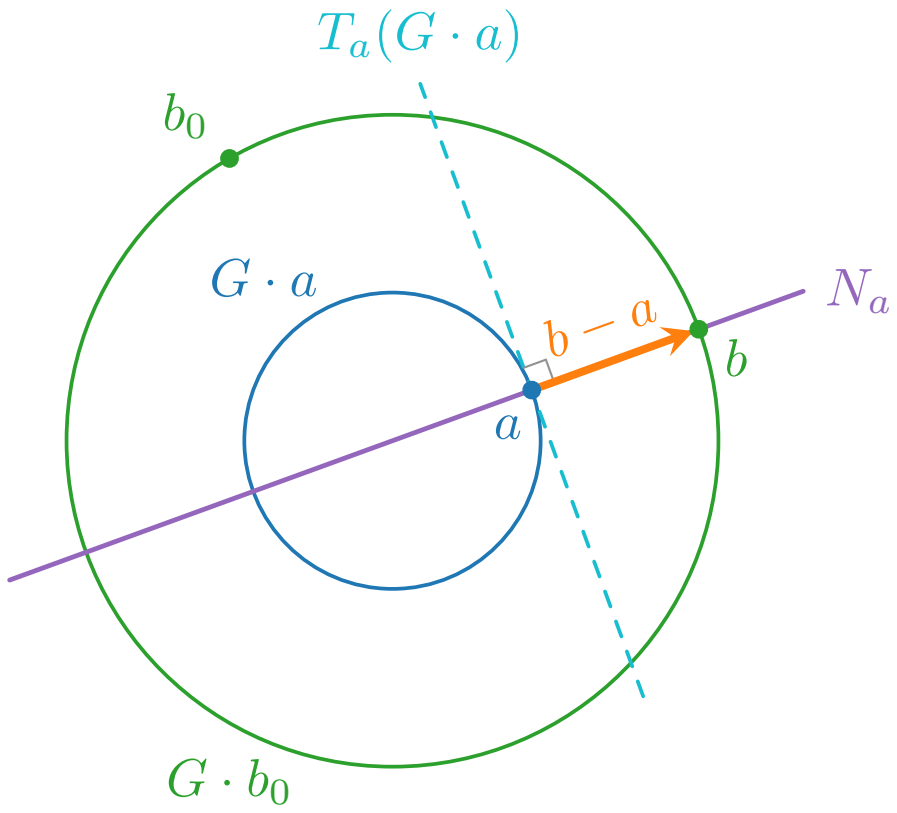

Another example is the standard action of $SO(2)$ on $\R^2$, illustrated in Figure~\ref{fig:normal}.
The nonzero orbits are concentric circles, and the normal space at a nonzero point $a$ is the radial line through $a$.
This line meets every orbit; in particular, it contains the closest point to $a$ on any other orbit.
The following general fact explains both examples~\cite[Lemma~1]{Dadok}.

\begin{lemma}
\label{lem:normal}
Let a compact Lie group $G$ act linearly and orthogonally on a finite-dimensional real inner product space $V$. For every $a\in V$, the normal space
$N_a:=\bigl(T_a(G\cdot a)\bigr)^\perp$
meets every $G$-orbit.
\end{lemma}

\begin{proof}
Fix $b_0\in V$ and choose $b\in G\cdot b_0$ closest to $a$, which is possible by compactness. Since the action preserves distances, $(a,b)$ is a closest pair between $G\cdot a$ and $G\cdot b_0$: for any $g,h\in G$,
\[
\|ga-hb_0\|=\|a-g^{-1}hb_0\|\geq\|a-b\|.
\]
Hence $b-a$ is perpendicular to $T_a(G\cdot a)$. The orbit $G\cdot a$ lies on a sphere centered at zero, so $a$ is also perpendicular to this tangent space. Therefore $b\in N_a$.
\end{proof}

Return to the action $Y\mapsto UYD^*$ on complex matrices, equipped with the real Frobenius inner product $\langle A,B\rangle_{\R}=\Rea\tr(AB^*)$. This action is orthogonal. Lemma~\ref{lem:normal} lets us fix any reference matrix $A$ and look for representatives normal to its orbit. Computing that normal space gives explicit linear conditions on the representatives.

\begin{lemma}
\label{lem:orientation}
Fix $A=[a_1\ \cdots\ a_n]\in\C^{d\times n}$. The real linear subspace
\[
N_A=\{Y=[y_1\ \cdots\ y_n]:AY^*=YA^*,\ \Ima(a_j^*y_j)=0\text{ for every }j\}
\]
is the normal space to $G\cdot A$ at $A$ and meets every $G$-orbit. In particular, every Parseval frame $Y_0$ has a representative $Y=UY_0D^*\in N_A$ with the same column norms.
\end{lemma}

\begin{proof}
Infinitesimal left unitary transformations and column phases give
\[
T_A(G\cdot A)=\{iHA+iA\Lambda:H=H^*,\ \Lambda\text{ real diagonal}\}.
\]
For these tangent vectors,
\[
\langle Y,iHA+iA\Lambda\rangle_{\R}
=\Ima\tr(HYA^*)+\sum_{j=1}^n\Lambda_{jj}\Ima(a_j^*y_j).
\]
Orthogonality for every Hermitian $H$ says that $YA^*$ is Hermitian, or $AY^*=YA^*$. Orthogonality for every real diagonal $\Lambda$ says that each $a_j^*y_j$ is real. These are precisely the equations defining $N_A$. Lemma~\ref{lem:normal} now supplies a representative in $N_A$ from every orbit. The action preserves Parsevalness and the column norms.
\end{proof}

\section{The case of Parseval frames with \texorpdfstring{$n\geq2d$}{n >= 2d}}\label{sec:parseval}

Given a Parseval frame $X=[x_1\ \cdots\ x_n]\in\C^{d\times n}$, we want a nearby Parseval frame whose squared column norms all equal $d/n$. Even when every column is nonzero, rescaling the columns to equal lengths generally destroys the Parseval condition. We will use the orbit representatives from Section~\ref{sec:orbits} to move along a short curve of Parseval frames while controlling the column norms.

The Parseval frames form the complex Stiefel manifold. The real Frobenius inner product induces a metric on this manifold that offers a geometric approach to the problem: search for a short geodesic from $X$ to an equal-norm frame. We will use a particularly simple class of geodesics. Since the Stiefel manifold lies in the sphere of radius $\sqrt d$, any great circle contained in the Stiefel manifold is a geodesic for the induced metric.

To specify a great circle through $X$, consider a point $Y$ that appears a quarter-turn from $X$. The circle then has the form
\begin{equation}\label{eq:circle}
Z(\theta)=X\cos\theta+Y\sin\theta.
\end{equation}
Which choices of $Y$ keep the whole circle Parseval? Expanding gives
\[
Z(\theta)Z(\theta)^*=I_d\cos^2\theta+YY^*\sin^2\theta
+(XY^*+YX^*)\sin\theta\cos\theta.
\]
Evaluating at $\theta=\pi/2$ and then at $\theta=\pi/4$ shows that the necessary and sufficient conditions are
\begin{equation}\label{eq:parseval}
YY^*=I_d,\qquad XY^*+YX^*=0.
\end{equation}
These conditions also give $\|Y\|_F^2=d$ and $\Rea\tr(XY^*)=0$, as required for~\eqref{eq:circle} to be a great circle.

We shall choose the circle so that its column norms become equal at some $\theta$. Writing $y_j$ and $z_j(\theta)$ for the $j$th columns of $Y$ and $Z(\theta)$, respectively,  we have
\[
\|z_j(\theta)\|^2=\|x_j\|^2\cos^2\theta+\|y_j\|^2\sin^2\theta
+2\Rea(x_j^*y_j)\sin\theta\cos\theta.
\]
The mixed terms prevent these squared norms from being weighted averages of those of $X$ and $Y$. We would therefore like to arrange
\begin{equation}\label{eq:columns}
\Rea(x_j^*y_j)=0\qquad\text{for every }j.
\end{equation}

For every Parseval frame $Y_0$,
Lemma~\ref{lem:orientation} gives a Parseval frame $Y$ in the $U(d)\times\mathbb{T}^n$ orbit of $Y_0$ that satisfies both~\eqref{eq:parseval} and~\eqref{eq:columns}.
Indeed,\footnote{This is the step that requires complex scalars.
Multiplication by $i$ converts the Hermitian condition in Lemma~\ref{lem:orientation} into the skew-Hermitian condition in~\eqref{eq:parseval}, while the continuous column-phase action supplies~\eqref{eq:columns}.
Over $\R$, column signs give no infinitesimal phase directions, and no real scalar plays the role of $i$, so this normal-space argument does not produce the required $Y$.} when $A=-iX$, it holds that $AY^*=YA^*$ is equivalent to $XY^*+YX^*=0$, and furthermore,
$\Ima(a_j^*y_j)=\Ima(i x_j^*y_j)=\Rea(x_j^*y_j)$.
The result is a large family of geodesics in the Stiefel manifold that will enable us to prove the following.

\begin{proposition}\label{thm:redundant}
Suppose $n\geq2d$ and $\varepsilon\geq0$, and let $X=[x_1\ \cdots\ x_n]\in\mathbb C^{d\times n}$ satisfy
\[
XX^*=I_d,
\qquad
\bigg|\|x_j\|^2-\frac dn\bigg|
\leq\varepsilon\frac{d}{n}
\quad\text{for every }j.
\]
Then there is an equal-norm Parseval frame $Z\in\mathbb C^{d\times n}$ such that
\[
\|Z-X\|_F^2
\leq 2d\bigg(1-\frac1{\sqrt{1+\varepsilon}}\bigg).
\]
\end{proposition}

\begin{proof}
If $X$ is equal-norm, take $Z=X$. Otherwise, we use the circle~\eqref{eq:circle}.

For the circle to reach the target squared norm $d/n$ at an angle $\theta$, we need
\[
\frac dn=\|x_j\|^2\cos^2\theta+\|y_j\|^2\sin^2\theta.
\]
Rearranging gives
\begin{equation}\label{eq:norms}
\|y_j\|^2
=\frac{d/n-\|x_j\|^2\cos^2\theta}{\sin^2\theta}
=\frac dn-\left(\|x_j\|^2-\frac dn\right)\cot^2\theta.
\end{equation}
The column norms of $Y$ need to compensate for those of $X$, with more compensation required when $\theta$ is small. By Schur--Horn, the prescribed squared norms are feasible exactly when they lie in $[0,1]$ and sum to $d$. The values in~\eqref{eq:norms} already sum to $d$, since $\sum_j\|x_j\|^2=d$. It remains to keep them in $[0,1]$; taking $\theta$ too small would force some values outside this interval.

Since $n\geq 2d$, the distance from $d/n$ to the nearer endpoint of $[0,1]$ is $d/n$. Thus deviations of size at most $d/n$ keep the prescribed squared norms in $[0,1]$. By~\eqref{eq:norms}, this is accomplished by taking $\theta$ large enough so that
\[
\cot^2\theta\cdot\max_j\left|\|x_j\|^2-\frac dn\right|\leq\frac dn.
\]
By our assumption on each $\|x_j\|^2$, we may satisfy this inequality by taking $\theta:=\arctan\sqrt\varepsilon$.

Schur--Horn now supplies a Parseval frame $Y_0$ with the prescribed squared norms in~\eqref{eq:norms}, and then Lemma~\ref{lem:orientation} supplies a frame $Y$ with the same squared norms satisfying~\eqref{eq:parseval} and~\eqref{eq:columns}.
Consequently, $Z=X\cos\theta+Y\sin\theta$ is an equal-norm Parseval frame with
\[
\|Z-X\|_F^2
=2d(1-\cos\theta)
=2d\bigg(1-\frac1{\sqrt{1+\varepsilon}}\bigg).
\qedhere
\]
\end{proof}

\section{Upper bound}\label{sec:general}

Proposition~\ref{thm:redundant} assumes $n\geq 2d$. 
When $d<n<2d$, the row space of $X$ occupies more than half of $\C^n$, but its orthogonal complement occupies less than half. 
This suggests applying the proposition to the missing rows of a unitary completion of $X$. 
Naimark complements were first used by Cahill and Casazza~\cite[Section~6]{CC} to relate different dimensions in the Paulsen problem.
The distance identity below allows this passage without a loss in the constant.

Complete the rows of $X$ to an orthonormal basis of $\C^n$, and collect the remaining rows in $X_\perp=[x^\perp_1\ \cdots\ x^\perp_n]\in\C^{(n-d)\times n}$. 
Then
\[
\begin{bmatrix}X\\X_\perp\end{bmatrix}\text{ is unitary},
\qquad X_\perp X_\perp^*=I_{n-d},\qquad X^*X+X_\perp^*X_\perp=I_n.
\]
The frame $X_\perp$ is a \emph{Naimark complement} of $X$. 
Taking diagonal entries in the last equation gives
\begin{equation}\label{eq:complement-norms}
\|x^\perp_j\|^2-\frac{n-d}{n}
=-\left(\|x_j\|^2-\frac dn\right).
\end{equation}
Consequently, taking a Naimark complement preserves the absolute column-norm errors. 
What remains is to transfer the distance estimate: a nearby frame should give a nearby complement. 
The freedom to choose orthonormal coordinates in the complement makes this possible.

\begin{lemma}\label{lem:complement-distance}
Let $X,X_\perp$ and $Y,Y_\perp $ be two pairs of Naimark complements, with $X,Y\in\C^{d\times n}$. There is a unitary $U\in U(n-d)$ such that
\[
\|X_\perp-UY_\perp\|_F^2
\leq\|X-Y \|_F^2.
\]
\end{lemma}

\begin{proof}
Setting $B:=XY_\perp ^*$, we may relate $XY^*$ and $X_\perp Y_\perp ^*$:
\[
(XY^*)(XY^*)^*
=X(Y^*Y)X^*
=X(I_n-Y_\perp^*Y_\perp)X^*
=I_d-BB^*,
\]
\[
(X_\perp Y_\perp^*)^*(X_\perp Y_\perp^*)
=Y_\perp(X_\perp^*X_\perp)Y_\perp^*
=Y_\perp(I_n-X^*X)Y_\perp^*
=I_{n-d}-B^*B.
\]
Indeed, the nonzero eigenvalues of $BB^*$ and $B^*B$ agree, and so the singular values of $XY^*$ and $X_\perp Y_\perp ^*$ agree apart from extra ones in the larger matrix.
This implies the second equality below:
\begin{align*}
\min_{V\in U(d)}\|X-VY\|_F^2
&=2d-2\sum_{j=1}^d\sigma_j(XY^*)\\
&=2(n-d)-2\sum_{j=1}^{n-d}\sigma_j(X_\perp Y_\perp^*)
=\min_{U\in U(n-d)}\|X_\perp -UY_\perp \|_F^2,
\end{align*}
where the first and last steps follow from the von Neumann trace inequality.
Since the left-hand side is at most $\|X-Y \|_F^2$, we are done.
\end{proof}

\begin{proposition}\label{thm:complex-all}
Suppose $n\geq d$ and $\delta\geq0$, and put $k=\min\{d,n-d\}$. 
Let $X=[x_1\ \cdots\ x_n]\in\mathbb C^{d\times n}$ satisfy
\[
XX^*=I_d,
\qquad
\bigg|\|x_j\|^2-\frac dn\bigg|
\leq\delta\frac{k}{n}
\quad\text{for every }j.
\]
Then there is an equal-norm Parseval frame $Z\in\mathbb C^{d\times n}$ such that
\[
\|Z-X\|_F^2
\leq 2k\bigg(1-\frac1{\sqrt{1+\delta}}\bigg).
\]
\end{proposition}

\begin{proof}
When $n=d$, take $Z=X$.
When $k=d$, apply Proposition~\ref{thm:redundant}.
In the remaining case where $k=n-d>0$, take a Naimark complement $X_\perp\in\mathbb C^{k\times n}$ of $X$.
Its squared column norms satisfy
\[
\bigg|\|x_j^\perp\|^2-\frac{k}{n}\bigg|
=\bigg|\|x_j\|^2-\frac dn\bigg|
\leq\delta\frac{k}{n},
\]
and so Proposition~\ref{thm:redundant} gives an equal-norm Parseval frame $Z'\in\mathbb{C}^{k\times n}$ such that
\[
\|Z'-X_\perp\|_F^2
\leq2k\bigg(1-\frac1{\sqrt{1+\delta}}\bigg).
\]
Now take a Naimark complement $Z'_\perp$ of $Z'$.
Then Lemma~\ref{lem:complement-distance} supplies a unitary $U$ for which the equal-norm Parseval frame $Z:=UZ'_\perp$ has the desired distance from $X$.
\end{proof}

Up to now, we have only considered Parseval frames that are nearly equal-norm.
For the Paulsen problem, we must also treat matrices that are nearly Parseval. 
To accomplish this, we make a nearly Parseval $F$ exactly Parseval by taking $(FF^*)^{-1/2}F$ before applying our existing machinery to make the result equal-norm, too. 

\begin{proof}[Proof of the upper bound in Theorem~2]
The case $\varepsilon=0$ is immediate, so assume $\varepsilon > 0$.
Given $F\in\mathcal N_{d,n}(\varepsilon)$, put $H=(FF^*)^{1/2}$ and $X=H^{-1}F$.
Then $X$ is Parseval and
\[
\bigg|\|x_j\|^2-\frac dn\bigg|
\leq\frac{2\varepsilon d}{(1-\varepsilon)n}
\quad\text{for every }j.
\]
Indeed, this follows from $(1-\varepsilon)I_d \preceq  H^2 \preceq  (1+\varepsilon)I_d$, $F=HX$, and that $F$ is $\varepsilon$-nearly equal norm; see the argument used in \cite[Proposition 3.3]{BC} for details. 
Set $k:=\min\{d,n-d\}$ and
$\delta:=\frac{2\varepsilon d}{(1-\varepsilon)k}$ so that the right-hand side above equals $\delta\frac{k}{n}$.
Then Proposition~\ref{thm:complex-all} gives an equal-norm Parseval frame $Z$ satisfying
\[
\|Z-X\|_F^2
\leq2k\bigg(1-\frac1{\sqrt{1+\delta}}\bigg)
\leq\frac{2k\delta}{2+\delta}
=\frac{2\varepsilon kd}{(1-\varepsilon)k+\varepsilon d}
\leq2\varepsilon d,
\]
where the second inequality follows from $2\sqrt{1+\delta}\leq2+\delta$, and the last uses $k\leq d$.

Change $Z$ if necessary to minimize $\|Z-X\|_F$ over $Z$'s orbit by left unitary rotation.
Then $M:=XZ^*$ is self-adjoint and positive semidefinite.
Indeed, if $XZ^*=V\Sigma W^*$, replacing $Z$ by $VW^*Z$ makes $XZ^*=V\Sigma V^*$ and minimizes the distance to $X$.
Furthermore, $M\preceq I_d$ since $X$ and $Z$ both have orthonormal rows.
With this matrix, we may write
\[
\|Z-F\|_F^2
=\operatorname{tr}\big((Z-F)(Z-F)^*\big)
=\operatorname{tr}(ZZ^*+FF^*-ZF^*-FZ^*)
=\operatorname{tr}(I_d+H^2-2HM).
\]
We split the right-hand side into terms weighted by the positive semidefinite matrices $I_d-M$ and $M$ so that we can apply the spectral bounds separately:
\[
\|Z-F\|_F^2
=\operatorname{tr}\big((I_d-M)(H^2+I_d)\big)
+\operatorname{tr}\bigl(M(H-I_d)^2\bigr).
\]
To bound these terms, we apply the assumption $(1-\varepsilon)I_d\preceq H^2\preceq(1+\varepsilon)I_d$.
For the first term, this implies $H^2+I_d\preceq (2+\varepsilon)I_d$.
For the second term, since every eigenvalue $\lambda$ of $H$ satisfies $|\lambda^2-1|\leq\varepsilon$, we have
\[
(\lambda-1)^2
\leq |\lambda-1|(\lambda+1)
=|\lambda^2-1|
\leq\varepsilon,
\]
and so $(H-I_d)^2\preceq\varepsilon I_d$.
This then gives
\[
\|Z-F\|_F^2
\leq (2+\varepsilon)\operatorname{tr}(I_d-M)+\varepsilon\operatorname{tr}M
=2\operatorname{tr}(I_d-M)+\varepsilon d.
\]
Finally, since
$2\operatorname{tr}(I_d-M) = 2d-2\operatorname{tr}M = \|Z-X\|_F^2$, we have
\[
\|Z-F\|_F^2
\leq\|Z-X\|_F^2+\varepsilon d
\leq 3\varepsilon d.
\qedhere
\]
\end{proof}

\section{Lower bound}\label{sec:lower}

In what follows, we generalize the obstruction given in~\cite[Example~9]{CFM}; see also~\cite[Appendix~A.1]{Ram} and~\cite[Example 4.12]{BKN}.
Modulo a Naimark complement, the main idea is to split the row and column indices into two parts with the same aspect ratio, and then construct a Parseval frame with unequal energies in the off-diagonal blocks.
Every equal-norm Parseval frame has equal energies in these blocks, thereby forcing the desired lower bound.

\begin{proof}[Proof of the lower bound in Theorem~\ref{thm:main}]
The case $\varepsilon=0$ follows by taking any equal-norm Parseval frame, so assume $\varepsilon>0$.
First suppose $n\geq2d$.
We choose the two parts as evenly as the common divisor permits. Write $g=\gcd(d,n)>1$, and set
\[
d'=\left\lfloor\frac g2\right\rfloor\frac dg,
\qquad
n'=\left\lfloor\frac g2\right\rfloor\frac ng.
\]
Then $d/3\leq d'\leq d/2$, $n'\geq2d'$, and
\begin{equation}\label{eq:balanced-blocks}
\frac{d'}{n'}
=\frac dn
=\frac{d-d'}{n-n'}.
\end{equation}
Let $A_1,A_2\in\C^{d'\times n'}$ consist of two disjoint sets of $d'$ rows of an $n'\times n'$ unitary discrete Fourier matrix.
Likewise, let $B_1\in\C^{d'\times(n-n')}$ and $B_2\in\C^{(d-2d')\times(n-n')}$ consist of disjoint rows of an $(n-n')\times(n-n')$ unitary discrete Fourier matrix.
All these choices are possible because $n'\geq2d'$ and $n-n'\geq d-d'$.
The matrix
\[
X=
\begin{bmatrix}
A_1&0\\
\sqrt\varepsilon\,A_2&\sqrt{1-\varepsilon}\,B_1\\
0&B_2
\end{bmatrix}
\]
has orthonormal rows.
Since every entry of a unitary Fourier matrix of order $m$ has modulus $m^{-1/2}$, its squared column norms are
\[
\|x_j\|^2=
\begin{cases}
(1+\varepsilon)\frac{d}{n}&\text{if }j\leq n'\\[2pt]
\big(1-\varepsilon \frac{d'}{d-d'}\big)\frac{d}{n}&\text{if }j>n'.
\end{cases}
\]
Thus $X$ satisfies~\eqref{eq:near-frame}.
Notably, as $\varepsilon\downarrow0$, $X$ converges to an orthodecomposable frame in $\mathcal E_{d,n}$.

Let $P$ project onto the first $d'$ coordinates and let $J=\{1,\ldots,n'\}$.
For a matrix $M$, write $M_J$ for its columns indexed by $J$.
The construction gives
\[
PX_{J^c}=0,
\qquad
\|(I_d-P)X_J\|_F^2=d'\varepsilon.
\]
For any equal-norm Parseval frame $Z$, on the other hand,~\eqref{eq:balanced-blocks} gives
\[
\|(I_d-P)Z_J\|_F^2
=\frac{n'd}{n}-\|PZ_J\|_F^2
=d'-\bigl(d'-\|PZ_{J^c}\|_F^2\bigr)
=\|PZ_{J^c}\|_F^2.
\]
The triangle inequality, followed by Cauchy--Schwarz, now yields
\begin{align*}
\sqrt{d'\varepsilon}
&=\|(I_d-P)X_J\|_F\\
&\leq\|(I_d-P)(X-Z)_J\|_F+\|(I_d-P)Z_J\|_F\\
&=\|(I_d-P)(X-Z)_J\|_F+\|P(Z-X)_{J^c}\|_F\\
&\leq\sqrt2\,\|Z-X\|_F.
\end{align*}
Consequently, $\|Z-X\|_F^2\geq d'\varepsilon/2\geq\varepsilon d/6$.
Taking $F=X$ proves the assertion when $n\geq2d$. 

Now suppose $d<n<2d$.
To use the construction above, pass to the complementary dimension $k=n-d$, for which $n>2k$.
Naimark complements preserve absolute column-norm errors, so the corresponding relative error is
\[
\delta=\frac{\varepsilon d}{k}.
\]
Our hypothesis gives $0<\delta\leq1$, and $\gcd(k,n)=\gcd(d,n)>1$.
The first construction therefore gives a Parseval frame $X\in\C^{k\times n}$ with squared column-norm errors at most $\delta k/n=\varepsilon d/n$ and squared distance at least $\delta k/6$ from every equal-norm Parseval frame.
Take a Naimark complement $X_\perp$ of $X$.
By~\eqref{eq:complement-norms}, $X_\perp$ has the same absolute column-norm errors and satisfies~\eqref{eq:near-frame}.
For any equal-norm Parseval frame $Z\in\C^{d\times n}$, take a Naimark complement $Z_\perp$.
Lemma~\ref{lem:complement-distance}, applied to the pairs $(X_\perp,X)$ and $(Z,Z_\perp)$,
gives $U\in U(k)$ such that
\[
\|Z-X_\perp\|_F^2
\ge \|UZ_\perp-X\|_F^2
\ge \frac{\delta k}{6}
= \frac{\varepsilon d}{6},
\]
where the second inequality holds because $UZ_\perp$ is an
equal-norm Parseval frame in $\mathbb C^{k\times n}$.
Taking $F=X_\perp$ completes the proof.
\end{proof}

\section*{Acknowledgments}

DGM was supported in part by NSF grant DMS 2220304 and AFOSR grant FA9550-26-1-B224.
TN was supported in part by NSF grants DMS 2324962 and CIF 2526630.
DGM thanks OpenAI for complimentary access to ChatGPT-6 Pro.
ChatGPT made theoretical contributions to this paper for which any human would be a co-author.
To distinguish from AI slop, we took care to explain how the proofs work, how one might arrive at them, and how the main ideas relate to prior work. 
We used ChatGPT to generate an initial draft, and then, after we completely rewrote the paper, we used ChatGPT to provide multiple rounds of feedback. 
All mathematical claims, citations, and computations were checked by the authors, who take full responsibility for the content of this paper.

\end{document}